\documentclass[10pt,a4paper,reqno]{amsart}
\usepackage{amsmath,amssymb,amsthm,comment}
\usepackage{mathtools}
\usepackage{bm}
\usepackage{xcolor}
\usepackage{tikz}

\usepackage{hyperref}

\newtheorem{thm}{Theorem}[section]

\newtheorem{cor}[thm]{Corollary}

\newtheorem{prop}[thm]{Proposition}
\theoremstyle{definition}

\newtheorem{algo}[thm]{Algorithm}
\theoremstyle{remark}
\newtheorem{rem}[thm]{Remark}
\numberwithin{equation}{section}
\newtheorem{exa}[thm]{Example}

\newtheorem{todo}{ToDo}

\def\<{\prec}
\def\>{\succ}
\def\O{{\mathcal O}}
\def\bes{\begin{equation*}}
\def\be{\begin{equation}}
\def\ee{\end{equation}}
\def\ees{\end{equation*}}
\def\dif{\operatorname{d}}

\allowdisplaybreaks

\def\bN{\mathbf{N}}
\def\bR{\mathbf{R}}
\newcommand{\K}{\operatornamewithlimits{K}}
\newcommand{\cG}{\mathcal{G}}  

\def\og{\otimes_g}

\def\bd{\mathbf{d}}

\def\<{\prec}
\def\>{\succ}
\def\O{{\mathcal O}}
\def\bes{\begin{equation*}}
\def\be{\begin{equation}}
\def\ee{\end{equation}}
\def\ees{\end{equation*}}
\def\dif{\operatorname{d}}

\allowdisplaybreaks
\def\NS{N\!S}

\def\og{\otimes_g}

\def\arcsinh{\operatorname{arcsinh}}

\def\ba{{\bf a}}
\def\bb{{\bf b}}

\def\bd{{\bf d}}

\begin{document}

\title{Continued fractions of the Gaussian compound means}
\author{Tomislav Buri\'c, Lenka Mihokovi\'c and Toni Milas}

\address{Tomislav Buri\'c, University
of Zagreb Faculty of Electrical Engineering and Computing, Unska 3, 10000 Zagreb, Croatia}
\email{tomislav.buric@fer.hr}

\address{Lenka Mihokovi\'c, University
of Zagreb Faculty of Electrical Engineering and Computing, Unska 3, 10000 Zagreb, Croatia}
\email{lenka.mihokovic@fer.hr}

\address{Toni Milas, University
of Zagreb Faculty of Mechanical Engineering and Naval Architecture, Ivana Lučića 5, Zagreb, Croatia}
\email{toni.milas@fsb.unizg.hr}

\maketitle

\begin{abstract}
	In this paper we represent Gaussian compound means by continued fractions.
	Starting from the asymptotic expansion of a symmetric compound, 
	we expand it into a $C$-fraction, 
	whose coefficients are computed by the algorithms described in this paper
	from the coefficients of the asymptotic expansion. 
	Then, by appropriate transformations, we obtain 
	the continued fraction of the compound at arbitrary arguments. 
	The method is illustrated on classical compounds, including those of the arithmetic,
	geometric and harmonic means and of some other classical means, 
	and extended to compounds of arbitrary power means. 
	As applications, we give and compare approximations of Gauss's constant and
	related constants and discuss the connection with the Ramanujan AGM
	continued fraction.
\end{abstract}

\section{Motivation and introduction}

	The arithmetic-geometric mean is a well-known mean obtained by a limiting iterative process of the arithmetic and geometric means in the following way:
	\bes\begin{aligned}
		&A_0=s,\quad G_0=t,\quad s,t\in\bR_+,\\
		&A_{n}=\frac{A_{n-1}+G_{n-1}}2,\qquad G_{n}=\sqrt{A_{n-1} G_{n-1}},\qquad n\ge 1.
	\end{aligned}\ees

	Both of these sequences converge to the same limit, which is called the arithmetic-geometric mean of the numbers $s$ and $t$. This mean was studied by Gauss a long time ago, but it is still an interesting research subject for many mathematicians. Because of its fast convergence properties, this method is used to construct efficient algorithms for computing classical constants, elementary transcendental functions and elliptic integrals (\cite{BorweinBorwein-1987}).

This process can be generalized to arbitrary bivariate means $M$ and $N$. By a bivariate mean we understand a function $F:\mathbb{R}_+\times\mathbb{R}_+\to\mathbb{R}_+ $ such that
\be\label{def-mean}
	\min(s,t)\le F(s,t)\le\max(s,t).
\ee
Then, we define the iterative algorithm:
	\be
		\begin{aligned}\label{compound}
			M_0(s, t) &= s, & N_0(s, t) &= t,\\
			M_n(s, t) &= M(M_{n-1}(s,t),N_{n-1}(s,t)),\quad
			&N_n(s, t) &= N(M_{n-1}(s,t), N_{n-1}(s,t)),\quad n\ge1.
		\end{aligned}
	\ee

If both of these sequences converge to the same limit, this common value is called the Gaussian compound mean of $s$ and $t$ and is denoted by $M\og N \, (s,t)$. The compound is also a solution of the Gaussian invariance equation:
	\bes
		M\og N \, (M(s,t),N(s,t)) = M\og N \, (s,t).
	\ees
	More details about this concept, as well as the existence and some properties of compound means, can be found in \cite[Ch.VI.3]{Bull-2003} and \cite{ToaderCostin}.

Compounds of two bivariate means, obtained by iterating the means until
	the two sequences meet at a common limit, rarely have a closed form and are
	therefore hard to analyze.
  It is therefore useful to find another way of representing and studying these means.

The asymptotic expansion \cite[Section~1.3]{Erd} of the mean $F(s,t)$ is a representation of the mean in the form
 	\bes
		F(x+s,x+t)=x\sum_{n=0}^\infty c_n(s,t)x^{-n},\quad x\to\infty.
	\ees
Usually, $c_n(s,t)$ are polynomials of degree $n$ in the variables $s$ and $t$, and if we consider homogeneous means, that is, $F(\lambda s,\lambda t)=\lambda F(s,t)$, then $c_n(s,t)$ are homogeneous polynomials.
The technique of developing asymptotic expansions of means is presented in a series of recently published papers \cite{ChenElVu-2013,El-2015-classical,ElVu-2014-10,ElVu-2014-09,ElVu-2014-04}. This new method has been successfully used in the comparison of classical means and in establishing various relations between means.

In \cite{BurEl-2015}, the authors derived the asymptotic expansion of the arithmetic-geometric mean and studied the convergence and stationary properties of the coefficients in this expansion.
More recently, in \cite{BurEl-2017}, this was generalized to the compound of two arbitrary means. The authors presented algorithms for computing the coefficients in the asymptotic expansions of the composition of two means and proved the fast convergence and stationary properties of this iterative process.

	The main aim of this paper is to obtain continued fractions for general compound means and to present algorithms for computing coefficients in such fractions. We will show how these coefficients can be calculated through known algorithms for transforming asymptotic expansions into continued fractions. Here we focus on the algorithmic side of this approach and on its numerical applications.

Some of the applications of the developed procedures are related to the connection of the compounds of the classical means with the complete elliptic
integral and the Gauss hypergeometric function. Let
\bes
	K(m)=\int_0^{\pi/2}\frac{\dif\!\theta}{\sqrt{1-m\sin^2\theta}}
\ees
denote the complete elliptic integral of the first kind and
\bes
	{}_2F_1(a,b;c;w)=\sum_{n=0}^\infty\dfrac{(a)_n(b)_n}{(c)_n\,n!}\,w^n
\ees the Gauss
hypergeometric function, which are connected through the relation
\bes
	\tfrac2\pi K(m)={}_2F_1\!\bigl(\tfrac12,\tfrac12;1;m\bigr).
\ees
In particular, Gauss's constant is defined through a value of the compound $A\og G$,
\be
	\label{def-GaussConst}
	\cG =\frac{1}{A\og G \, (1,\sqrt2) },
\ee
and later we also derive its relations with other compounds.
It is also the value of this relation at $m=\tfrac12$, namely
\be\label{GaussConst-K}
	\cG=\tfrac{\sqrt2}{\pi}K(\tfrac12)
=\tfrac1{\sqrt2}\,{}_2F_1(\tfrac12,\tfrac12;1;\tfrac12)=0.834626841674\ldots
\ee
The constant $\cG$ determines the lemniscate
constant $\varpi=\pi\cG$ and the value $\Gamma(1/4)^2=(2\pi)^{3/2}\cG$. The
continued fractions of $A\og G$ and of related compounds derived in this paper give
approximations of $\cG$, and hence of $\varpi$ and $\Gamma(1/4)$.

The constant $\cG$ has a rich arithmetic structure. Its regular continued
fraction expansion is (see \cite{OEIS-A053002})
\be\label{GaussConst-scf}
\begin{aligned}
\cG &=[0;1,5,21,3,4,14,1,1,1,1,1,3,1,15,\dots] \\
 &=0+\cfrac{1}{1+\cfrac{1}{5+\cfrac{1}{21+\cfrac{1}{3+\cdots}}}}\,.
\end{aligned}
\ee
 Continued fractions of polynomial type
for $\Gamma(1/4)^2/\sqrt{2\pi}=2\pi\cG$, together with their exact rates of
convergence, are collected in \cite[Section~5.11]{Cohen-2026}. The fastest of
them, \cite[5.11.31]{Cohen-2026}, gives
\be\label{GaussConst-Cohen}
	\cG=\frac{1}{2\pi}\Biggl(\frac{26}{5}+\cfrac{6}{135+\cfrac{450}{443+\cfrac{3276}
	{927+\cdots}}}\Biggr),
\ee
whose $n$th partial denominator is $a_n=88n^2+44n+3$ and whose $(n+1)$st
partial numerator is $b_n=2n(2n+3)(4n+1)(4n+5)$, $n\in\bN$. 

Rapidly converging series
representations are known as well. Following \cite[p.~421]{Finch-2003},
$\cG$ admits the theta-type expansions
\begin{align}
	\cG &=\Biggl[\,\sum_{n=-\infty}^{\infty}(-1)^n e^{-\pi n^2}\Biggr]^{2}
	\label{GaussConst-series1}\\
	&=2^{5/4}e^{-\pi/3}\Biggl[\,\sum_{n=-\infty}^{\infty}(-1)^n
	e^{-2\pi(3n+1)n}\Biggr]^{2}, \label{GaussConst-series2}
\end{align}
whose terms decay super-geometrically, so that only a handful of them already
yield many correct digits. Series representations for the constant $\cG$ also appear in
applications. For instance, in the closed-form evaluation of the electric field
and potential of a regular array of infinitely long parallel line charges,
expressed through lemniscate functions, $\cG$ arises as the value of certain
lattice sums at the origin, and combining two of them gives a rapidly converging
series of hyperbolic secants for $\cG$ \cite[(14)]{VigrenDieckmann-2020}.

The Ramanujan AGM continued fraction
\be\label{def-Reta}
	\mathcal{R}_\eta(s,t)=\cfrac{s}{\eta+\cfrac{t^2}{\eta+\cfrac{4s^2}
	{\eta+\cfrac{9t^2}{\eta+\cdots}}}},\qquad s,t,\eta>0,
\ee
satisfies, in its normalized form $\mathcal{R}(s,t):=\mathcal{R}_1(s,t)$, the
arithmetic-geometric mean relation \cite[(1-2)]{BorCraFee-2004} (see
\cite{BorCra-2004} for complex parameters)
\be\label{Ram-AGM}
	\mathcal{R}\!\left(\tfrac{s+t}{2},\sqrt{st}\right)
	=\tfrac12\bigl(\mathcal{R}(s,t)+\mathcal{R}(t,s)\bigr).
\ee
Although $\mathcal{R}$ and $A\og G$ are not equal, they are closely related:
both are connected with the arithmetic-geometric mean step $(s,t)\mapsto\bigl(\tfrac{s+t}{2},\sqrt{st}\bigr)$, and both reduce to the
complete elliptic integral $K$ (see \cite[Theorem~3.3 and (6-1)]{BorCraFee-2004}
and \eqref{mu-Kprime} below), hence, at the lemniscatic value
$m=\tfrac12$, to $\Gamma(1/4)$. Both are also connected with the Gauss
hypergeometric function: $A\og G\,(1-u,1+u)=1/{}_2F_1(\tfrac12,\tfrac12;1;u^2)$
for $0\le u<1$ (\cite[Remark~3.3]{BurMih-Gauss}), while on the diagonal
\be\label{R-2F1-Psi}
	\mathcal{R}(v,v)=\frac{2v}{1+v}\,{}_2F_1\bigl(\lambda,1;1+\lambda;-1\bigr)
	=\frac12\Bigl(\psi\bigl(\tfrac34+\tfrac1{4v}\bigr)-\psi\bigl(\tfrac14+\tfrac1{4v}\bigr)\Bigr),
\ee
where $\lambda=\tfrac12+\tfrac1{2v}$, $v>0$, and $\psi$ is the digamma function
\cite[\S4]{BorCraFee-2004}, and this value is computed in \cite[\S\S4, 7, 8]{BorCraFee-2004} by the Gauss
continued fraction for ${}_2F_1(\lambda,1;1+\lambda;-1)$, see
\cite[Section~6.1.1]{JonesThron}.

It is instructive to contrast this with the computational behavior of
$\mathcal{R}$: in \cite{BorCraFee-2004} the case $s\approx t$ is singled
out as the problematic scenario, since the associated series converge
slowly precisely when the two arguments are close, and in this regime
$\mathcal{R}(s,t)$ is evaluated through a transformation formula whose
leading term is the diagonal value of $\mathcal{R}$ at the point
$A\og G\,(s,t)$. Our asymptotic
expansions behave in the opposite way. They already yield a good
approximation from only finitely many terms exactly when the arguments
are relatively close. In this regime they therefore supply the argument
$A\og G\,(s,t)$ of that leading term, which will be shown to give an advantage in 
approximating $\mathcal{R}(s,t)$ with such arguments.

The paper is organized as follows. In Section~\ref{sec-asymexpcomp} we recall an efficient recursive formula for the coefficients in the asymptotic expansion of an arbitrary compound mean. In Section~\ref{sec-cf} we write this expansion as a power series in $t^2/x^2$ and expand it into a $C$-fraction, which exists for every compound with an asymptotic power series expansion; a transformation then gives the continued fraction of the compound at arbitrary arguments. In Section~\ref{sec-exa} we present examples and applications to the arithmetic-geometric mean, Gauss's constant and related constants, the Ramanujan AGM continued fraction, compounds with nonregular $C$-fractions and the compounds of power means.

\section{Asymptotic expansion of the compound mean}
\label{sec-asymexpcomp}

Throughout the paper we use the notation $P[n,r,\ba]$ for the coefficients arising in the transformation of a power of an asymptotic series, introduced in \cite{ChenElVu-2013} and used systematically in \cite{BurElMih-2024,BurMih-Gauss}. If
	\[
		g(x)\sim \sum_{n=0}^\infty a_n x^{-n},\qquad x\to\infty,
	\]
	is an asymptotic expansion with $a_0\neq0$ and $\ba=(a_n)_{n\in\bN_0}$ is its coefficient sequence, then for every real $r$ the $r$-th power of $g$ has the asymptotic expansion
	\[
		[g(x)]^{r}\sim \sum_{n=0}^\infty P[n,r,\ba]\,x^{-n},\qquad x\to\infty,
	\]
	so that $P[n,r,\ba]$ denotes the coefficient of $x^{-n}$ in $[g(x)]^r$. It depends only on the power $r$ and on the initial sequence $\ba$, and is given by $P[0,r,\ba]=a_0^r$ and
	\[
		P[n,r,\ba]=\frac1{na_0}\sum_{k=1}^n\bigl[k(1+r)-n\bigr]a_k\,P[n-k,r,\ba],\qquad n\in\bN.
	\]

Consider two symmetric homogeneous means $M$ and $N$ whose asymptotic expansions as $x\to\infty$ are of the form
	\be \label{Mexp}
		M(x-t,x+t)=\sum_{k=0}^\infty a_k t^{2k}x^{-2k+1}
	\ee
	and
	\be\label{Nexp}
		N(x-t,x+t)=\sum_{k=0}^\infty b_k t^{2k}x^{-2k+1}.
	\ee
The property \eqref{def-mean} implies that $a_0=b_0=1$,
and because these means are symmetric, only even powers of $t$ appear. The asymptotic expansion of the Gaussian compound was derived in \cite{BurMih-Gauss}, and the more general nonsymmetric case in \cite{BurMihMil-2026}. For completeness we recall this result, since it provides the coefficients $(\gamma_n)$ to which the continued fraction algorithm of the next section is applied.

Let $z=z(\ba,\bb)$ denote the smallest index $m\ge0$ for which $a_m\neq b_m$; since $a_0=b_0=1$, one has $z\ge1$. If $\ba=\bb$, then $M\og N$ has the same expansion as $M$, and we exclude this trivial case. For two coefficient sequences $\ba$ and $\bb$ we define the auxiliary sequences $\bd^+(\ba,\bb)=(d_n^+(\ba,\bb))_{n\in\bN_0}$ and $\bd^-(\ba,\bb)=(d_n^-(\ba,\bb))_{n\in\bN_0}$ by
	\bes
		d_n^+(\ba,\bb)=a_n+b_n,\qquad d_n^-(\ba,\bb)=b_{n+z}-a_{n+z}.
	\ees

The Gaussian compound $M\og N$ possesses an asymptotic expansion of the same type,
	\be\label{MogNexp}
		M\og N\, (x-t,x+t)=\sum_{n=0}^\infty \gamma_n t^{2n}x^{-2n+1},
	\ee
whose coefficients are, by \cite[Theorem 2.2]{BurMih-Gauss} (stated there for
$\tfrac12\bd^{\pm}(\ba,\bb)$, which only removes the factor $\tfrac12$ since
$P[n,r,\lambda\ba]=\lambda^rP[n,r,\ba]$), given by the recursion
	\be\label{gamma-gauss}
	\begin{aligned}
		\gamma_0&=1,\qquad \\
		\gamma_n&=\frac12\sum_{k=0}^{\lfloor \frac{n}{2z}\rfloor}\gamma_k
			\sum_{j=0}^{n-2zk} P[j,2k,\bd^-(\ba,\bb)]\,P[n-2zk-j,-2k+1,\bd^+(\ba,\bb)],\quad n\ge1.
	\end{aligned}
	\ee
For the generic case $z=1$, the first few coefficients read
	\be\label{gamma-gauss-first}
	\begin{aligned}
		\gamma_0&=1,\\
		\gamma_1&=\tfrac12(a_1+b_1),\\
		\gamma_2&=\tfrac12(a_2+b_2)+\tfrac18(a_1-b_1)^2(a_1+b_1),\\
		\gamma_3&=\tfrac12(a_3+b_3)-\tfrac1{16}(a_1-b_1)\bigl(a_1^2-b_1^2-4(a_2-b_2)\bigr)(a_1+b_1),\\
		\gamma_4&=\tfrac12(a_4+b_4)+\tfrac14(a_1-b_1)(a_1+b_1)(a_3-b_3)
			+\tfrac18(a_1+b_1)(a_2-b_2)^2\\
			&\quad+\tfrac1{32}(a_1-b_1)^2\bigl((a_1-b_1)^2-2(a_1+b_1)\bigr)(a_2+b_2)
			-\tfrac18(a_1-b_1)(a_1+b_1)^2(a_2-b_2)\\
			&\quad+\tfrac1{128}(a_1-b_1)^2(a_1+b_1)\bigl((a_1-b_1)^4+4(a_1+b_1)^2\bigr).
	\end{aligned}
	\ee

Throughout we write
\be\label{def-AB}
	A=A(s,t)=\frac{s+t}{2},\qquad B=B(s,t)=\frac{t-s}{2},
\ee
so that the symmetric case $s=-t$ corresponds to $A=0$, $B=t$.

Corollary~2.3 of \cite{BurMih-Gauss}, written in the variables $A$ and $B$, then gives the general, so-called two-variable
expansion, as $x \to \infty$:
\be\label{MoN-AV-expansion}
\begin{aligned}
	M{}&\og N \, (x+s,x+t)
	=x+A+\tfrac12 B^2(a_1+b_1)\,x^{-1}
	-\tfrac12 A\,B^2(a_1+b_1)\,x^{-2}\\
	&+B^2\!\left(\tfrac12 B^2(a_2+b_2)+\tfrac12 A^2(a_1+b_1)
		+\tfrac18 B^2(a_1+b_1)(a_1-b_1)^2\right)x^{-3}
	+\O(x^{-4}).
\end{aligned}
\ee

\section{Continued fractions of the compound means}\label{sec-cf}

In the previous section we recalled the recursive algorithm for the
coefficients $(\gamma_n)$ in the asymptotic expansion \eqref{MogNexp} of the
compound mean of two given means $M$ and $N$. With the substitution
\be\label{def-w}
	 w=\frac{t^2}{x^2},
\ee
factoring out $x$, this expansion
reads
\be\label{def-Phi}
	M\og N\, (x-t,x+t)=x\,\Phi(w),
\ee
where
\be\label{Phi-series}
	\Phi(w)=\sum_{n=0}^\infty\gamma_n w^n,\qquad \gamma_0=1,
\ee
so the coefficients of the power series $\Phi$ are precisely the numbers
$\gamma_n$, and $\Phi$ itself does not depend on $t$. We therefore first expand
$\Phi$ into a continued fraction in the variable $w$, which is always possible,
and return to the variable $x$ only afterwards.

\subsection{$C$-fractions}
Throughout this section $\Phi$ denotes a formal power series of the form
\eqref{Phi-series} whose coefficients need not be those of a compound.
Every formal power series with a nonzero constant term can be expanded into a
continued fraction.
We start by recalling the following result of Leighton
and Scott \cite{LeightonScott-1939}, in the form given in \cite{Sokal-2023}.

\begin{prop}[{\cite[Proposition~2.1]{Sokal-2023}}]\label{prop-LS}
Let $\Psi(w)$ be a formal power series with coefficients in a field, with
$\Psi(0)\neq0$. Then $\Psi(w)$ can be represented by a continued fraction of the
form
\be\label{Cfrac-general}
	\Psi(w)=\cfrac{\nu_0}{1-\cfrac{\nu_1w^{\rho_1}}{1-\cfrac{\nu_2w^{\rho_2}}{1-\cdots}}}\,,
	\qquad \rho_m\in \bN,
\ee
which is unique modulo equivalence. This continued fraction is terminating if and
only if $\Psi(w)$ represents a rational function.
\end{prop}

Here the fraction \eqref{Cfrac-general} is terminating if $\nu_{k+1}=0$ for some
$k$, and two terminating fractions are equivalent if they have the same length
$k$ and the same values of $\nu_1,\dots,\nu_k$ and $\rho_1,\dots,\rho_k$; the values
after the first vanishing numerator play no role.
Continued fractions of the form \eqref{Cfrac-general} are called (general)
$C$-fractions, and regular $C$-fractions if $\rho_m=1$ for all $m$
(\cite{Sokal-2023}).

Let $\Phi\neq1$ (that is, $\gamma_n\neq0$ for some $n\ge1$) be a formal power
series \eqref{Phi-series}. It is convenient to apply
Proposition~\ref{prop-LS} to $1/\Phi$ rather than to $\Phi$, since this leads
directly to the form \eqref{cf-MogN-xt} of the continued fraction of the
compound.

\begin{prop}\label{prop-Cfrac}
Let $\Phi\neq1$ be a formal power series \eqref{Phi-series}. Then
\be\label{alg-T}
	\Phi(w)=1-\cfrac{\nu_1w^{\rho_1}}{1-\cfrac{\nu_2w^{\rho_2}}{1-\cdots}}\,,
\ee
where the coefficients and the exponents are obtained
as follows. Put $T_1=1-\Phi$; as long as $T_m\neq0$, the exponent $\rho_m$ is
the index of the first nonzero coefficient of $T_m$, $\nu_m$ is this
coefficient, and
\be\label{alg-T-rec}
	T_{m+1}=1-\frac{\nu_m w^{\rho_m}}{T_m}.
\ee
Moreover, the approximant $\Phi_n$ of \eqref{alg-T} with $n$ numerators
satisfies
\be\label{Cfrac-order}
	\Phi(w)-\Phi_n(w)=\O\bigl(w^{\,\rho_1+\dots+\rho_{n+1}}\bigr),\qquad w\to0.
\ee
\end{prop}

\begin{proof}
Let $T_m$ denote the tail of \eqref{alg-T} beginning with the $m$-th numerator
\be\label{def-tails}
	T_m=\cfrac{\nu_mw^{\rho_m}}{1-\cfrac{\nu_{m+1}w^{\rho_{m+1}}}
	{1-\cfrac{\nu_{m+2}w^{\rho_{m+2}}}{1-\cdots}}}\,,\qquad m\in\bN,
\ee
so that
\be\label{tails-rel}
	\Phi=1-T_1,\qquad T_m=\frac{\nu_mw^{\rho_m}}{1-T_{m+1}},
\ee
with $T_{k+1}=0$ if the fraction has $k$ numerators. Since $T_{m+1}$ has no constant term,
$T_m=\nu_mw^{\rho_m}\bigl(1+\O(w)\bigr)$, which identifies $\rho_m$ and $\nu_m$,
and solving for $T_{m+1}$ gives \eqref{alg-T-rec}. 
Finally, let $T_m^{(n)}$ denote the tails of the approximant $\Phi_n$, that is,
$T_{n+1}^{(n)}=0$ and $T_m^{(n)}=\nu_mw^{\rho_m}/\bigl(1-T_{m+1}^{(n)}\bigr)$ for
$m=n,\dots,1$, so that $\Phi_n=1-T_1^{(n)}$. Since $T_{m+1}$ and $T_{m+1}^{(n)}$
have no constant term,
\[
	T_m-T_m^{(n)}
	=\frac{\nu_mw^{\rho_m}\bigl(T_{m+1}-T_{m+1}^{(n)}\bigr)}
	{\bigl(1-T_{m+1}\bigr)\bigl(1-T_{m+1}^{(n)}\bigr)}
	=\O\bigl(w^{\rho_m}\bigr)\bigl(T_{m+1}-T_{m+1}^{(n)}\bigr).
\]
Starting from $T_{n+1}-T_{n+1}^{(n)}=T_{n+1}=\O\bigl(w^{\rho_{n+1}}\bigr)$ and
proceeding down to $m=1$ gives
$\Phi-\Phi_n=-\bigl(T_1-T_1^{(n)}\bigr)=\O\bigl(w^{\rho_1+\dots+\rho_{n+1}}\bigr)$,
which is \eqref{Cfrac-order}.
\end{proof}

We call the representation
in \eqref{alg-T} 
the $C$-fraction
of $\Phi$. Returning to the variable
$x$, it gives a continued fraction for the compound mean.

Proposition~\ref{prop-LS} is proved in \cite{Sokal-2023} by the
so-called primitive algorithm, which removes one level at a time by a division of
power series, as in the recursion \eqref{alg-T-rec}. The division can be avoided,
which yields the Euler--Viscovatov algorithm \cite[(2.7)]{Sokal-2023}: each step
needs only a subtraction of two power series and a shift, so the first $N$ levels
cost $\O(N^2)$ arithmetic operations, compared with $\O(N^3)$ for the primitive
algorithm. By Proposition~\ref{prop-Cfrac}, the numbers $\rho_m$ and $\nu_m$ are
the exponents and numerators of the representation \eqref{Cfrac-general} of
$1/\Phi$, with $\nu_0=1$. We therefore apply the Euler--Viscovatov algorithm to
$1/\Phi$, in the general form stated in \cite[Section~2]{Sokal-2023} after
(2.8), where the starting series $g_{-1}$ may be any formal power series with
constant term $1$ and $g_0$ is $g_{-1}$ times the expanded series divided by
its constant term. The choice
$g_{-1}=\Phi$ gives $g_0=1$, so that no division of power series is needed at
all, and the algorithm reads as follows.

\begin{algo}\label{alg-EV}
Let $\Phi\neq1$ be a formal power series \eqref{Phi-series}. Put $g_{-1}=\Phi$
and $g_0=1$. For $m=1,2,\dots$, as long as $g_{m-1}\neq g_{m-2}$:
\begin{enumerate}
\item[(i)] $\rho_m$ is the index of the first nonzero coefficient of
$g_{m-1}-g_{m-2}$, and $\nu_m$ is this coefficient;
\item[(ii)] $g_m=\nu_m^{-1}w^{-\rho_m}\bigl(g_{m-1}-g_{m-2}\bigr)$.
\end{enumerate}
Then $\rho_m$ and $\nu_m$ are the exponents and the coefficients of the
$C$-fraction \eqref{alg-T} of $\Phi$.
\end{algo}

\begin{thm}\label{thm-MogNC}
Let $M$ and $N$ be symmetric homogeneous means with asymptotic expansions
\eqref{Mexp} and \eqref{Nexp} $(a_0=b_0=1)$ whose Gaussian compound $M\og N$
exists, and let $\nu_m$, $\rho_m$ be the coefficients of the $C$-fraction
\eqref{alg-T} of the series $\Phi\neq1$ in \eqref{def-Phi}. Then
\be\label{cf-MogN-xt}
	M\og N\, (x-t,x+t)
	=x-\cfrac{\nu_1t^{2\rho_1}x^{2-2\rho_1}}{x-\cfrac{\nu_2t^{2\rho_2}x^{2-2\rho_2}}
	{x-\cfrac{\nu_3t^{2\rho_3}x^{2-2\rho_3}}{x-\cdots}}}\,,
\ee
in the sense that the approximant with $n$ numerators differs from the
asymptotic expansion \eqref{MogNexp} by
$\O\bigl(x^{\,1-2(\rho_1+\dots+\rho_{n+1})}\bigr)$ as $x\to\infty$.
The numbers $\nu_m$ and $\rho_m$, computed by Algorithm~\ref{alg-EV}, 
depend only on the coefficients $\ba$ and $\bb$, and not on $t$.
\end{thm}

\begin{proof}
Put $R_m=xT_m$, with $T_m$ the tails \eqref{def-tails}. Since
$x^2w^{\rho_m}=t^2w^{\rho_m-1}$, multiplying \eqref{tails-rel} by $x$ gives
$x\,\Phi=x-R_1$ and $R_m=\nu_mt^2w^{\rho_m-1}/(x-R_{m+1})$, which is the
equivalence transformation of \eqref{alg-T} with the factor $x$ at each level.
By \eqref{def-Phi} this gives
\be\label{cf-MogN-C}
	M\og N\, (x-t,x+t)
	=x-\cfrac{\nu_1t^2w^{\rho_1-1}}{x-\cfrac{\nu_2t^2w^{\rho_2-1}}
	{x-\cfrac{\nu_3t^2w^{\rho_3-1}}{x-\cdots}}}\,,
\ee
and the substitution \eqref{def-w}, $t^2w^{\rho_m-1}=t^{2\rho_m}x^{2-2\rho_m}$,
gives \eqref{cf-MogN-xt}. The same computation applies to the approximants: the
approximant of \eqref{cf-MogN-xt} with $n$ numerators equals $x\,\Phi_n(w)$, and
by \eqref{Cfrac-order}, since $w\to0$ as $x\to\infty$,
\[
	x\bigl(\Phi(w)-\Phi_n(w)\bigr)=x\,\O\bigl(w^{\,\rho_1+\dots+\rho_{n+1}}\bigr)
	=\O\bigl(x^{\,1-2(\rho_1+\dots+\rho_{n+1})}\bigr),\qquad x\to\infty. \qedhere
\]
\end{proof}

If $\rho_m=1$ for all $m$, the $C$-fraction of $\Phi$ is regular and all
partial numerators of \eqref{cf-MogN-xt} equal $\nu_mt^2$.

The compound at arbitrary arguments is obtained by a translation.

\begin{cor}\label{cor-MogN-st}
Under the assumptions of Theorem~\ref{thm-MogNC}, let $s\neq t$, and let $A$
and $B$ be as in \eqref{def-AB}. Then
\be\label{cf-MogN-st}
	M\og N\, (x+s,x+t)
	=x+A-\cfrac{\nu_1B^2\omega^{\rho_1-1}}{x+A-\cfrac{\nu_2B^2\omega^{\rho_2-1}}
	{x+A-\cdots}}\,,\qquad \omega=\frac{B^2}{(x+A)^2},
\ee
in the sense that the approximant with $n$ numerators differs from the
asymptotic expansion of $M\og N\,(x+s,x+t)$ in powers of $x^{-1}$, whose first
terms are given in \eqref{MoN-AV-expansion}, by
$\O\bigl(x^{\,1-2(\rho_1+\dots+\rho_{n+1})}\bigr)$ as $x \to \infty$. Furthermore,
the compound has the formal representation
\be\label{cf-MogNst-C}
	M\og N\, (s,t)
	=A-\cfrac{\nu_1B^2\omega^{\rho_1-1}}{A-\cfrac{\nu_2B^2\omega^{\rho_2-1}}
	{A-\cdots}}\,,\qquad \omega=\frac{B^2}{A^2}.
\ee
\end{cor}

\begin{proof}
Since $M\og N\,(x+s,x+t)=M\og N\,(x+A-B,\,x+A+B)$, the substitution
$x\mapsto x+A$, $t\mapsto B$ in \eqref{cf-MogN-C} gives \eqref{cf-MogN-st}, and
its approximant with $n$ numerators differs from the expansion of
$(x+A)\,\Phi\bigl(B^2(x+A)^{-2}\bigr)$ in powers of $(x+A)^{-1}$ by
$\O\bigl((x+A)^{1-2(\rho_1+\dots+\rho_{n+1})}\bigr)$, by Theorem~\ref{thm-MogNC}. An
asymptotic expansion in powers of $(x+A)^{-1}$ and the one in powers of
$x^{-1}$ are obtained from each other by re-expansion, which gives the claim.
Finally, since
\bes 
	A(x+s,x+t)=x+A(s,t), \qquad B(x+s,x+t)=B(s,t)=B,
\ees
the shift $x$ merely translates the central point, and formally setting $x=0$
gives \eqref{cf-MogNst-C}.
\end{proof}

By \eqref{cf-MogN-C}, the factor $t^2$ in every partial numerator is the
variable $w$ of the $C$-fraction, multiplied by $x^2$ through the equivalence
transformation. If $\rho_m>1$, the $m$-th partial numerator of
\eqref{cf-MogN-xt} contains the power $x^{2-2\rho_m}$; another equivalence
transformation moves it into the denominators.

\subsection{The first levels of the $C$-fraction}
The first levels follow directly from Algorithm~\ref{alg-EV}.

\begin{prop}\label{prop-first}
Let $\Phi$ be a formal power series \eqref{Phi-series}. If $\gamma_1\neq0$, then
$\rho_1=1$ and 
\bes
	\nu_1=-\gamma_1.
\ees
If, moreover, $\gamma_2\neq0$, then $\rho_2=1$ and
\bes
	\nu_2=\frac{\gamma_2}{\gamma_1},
\ees
 and if also $\gamma_1\gamma_3-\gamma_2^2\neq0$, then
$\rho_3=1$ and
\be\label{nu-first}
	\nu_3=\frac{\gamma_1\gamma_3-\gamma_2^2}{\gamma_1\gamma_2}
	=\frac{\gamma_3}{\gamma_2}-\frac{\gamma_2}{\gamma_1}.
\ee
If, also, $\gamma_2\gamma_4-\gamma_3^2\neq0$, then $\rho_4=1$ and
\be\label{nu-four}
	\nu_4=\frac{\gamma_1(\gamma_2\gamma_4-\gamma_3^2)}{\gamma_2(\gamma_1\gamma_3-\gamma_2^2)}.
\ee
\end{prop}

\begin{proof}
We apply Algorithm~\ref{alg-EV} with $g_{-1}=\Phi$ and $g_0=1$. Since
\[
	g_0-g_{-1}=-\gamma_1w-\gamma_2w^2-\gamma_3w^3-\gamma_4w^4-\cdots
\]
and $\gamma_1\neq0$, step (i) gives $\rho_1=1$ and $\nu_1=-\gamma_1$, and step (ii) gives
\[
	g_1=1+\frac{\gamma_2}{\gamma_1}w+\frac{\gamma_3}{\gamma_1}w^2+\frac{\gamma_4}{\gamma_1}w^3+\O(w^4).
\]
Hence
$g_1-g_0=\frac{\gamma_2}{\gamma_1}w+\frac{\gamma_3}{\gamma_1}w^2+\frac{\gamma_4}{\gamma_1}w^3+\O(w^4)$,
and for $\gamma_2\neq0$ we obtain $\rho_2=1$, $\nu_2=\gamma_2/\gamma_1$ and
\[
	g_2=1+\frac{\gamma_3}{\gamma_2}w+\frac{\gamma_4}{\gamma_2}w^2+\O(w^3).
\]
Next,
\[
	g_2-g_1=\Bigl(\frac{\gamma_3}{\gamma_2}-\frac{\gamma_2}{\gamma_1}\Bigr)w
	+\Bigl(\frac{\gamma_4}{\gamma_2}-\frac{\gamma_3}{\gamma_1}\Bigr)w^2+\O(w^3),
\]
whose first coefficient equals $(\gamma_1\gamma_3-\gamma_2^2)/(\gamma_1\gamma_2)$.
If it does not vanish, we obtain $\rho_3=1$, \eqref{nu-first} and
\[
	g_3=1+\frac{\gamma_1\gamma_4-\gamma_2\gamma_3}{\gamma_1\gamma_3-\gamma_2^2}\,w+\O(w^2).
\]
Finally,
\[
	g_3-g_2=\Bigl(\frac{\gamma_1\gamma_4-\gamma_2\gamma_3}{\gamma_1\gamma_3-\gamma_2^2}
	-\frac{\gamma_3}{\gamma_2}\Bigr)w+\O(w^2)
	=\frac{\gamma_1(\gamma_2\gamma_4-\gamma_3^2)}{\gamma_2(\gamma_1\gamma_3-\gamma_2^2)}\,w+\O(w^2),
\]
so that for $\gamma_2\gamma_4-\gamma_3^2\neq0$ we obtain $\rho_4=1$ and \eqref{nu-four}.
\end{proof}

Under the assumptions of Proposition~\ref{prop-first}, the first levels of
\eqref{cf-MogN-xt} read
\be\label{cf-MogNsym-gamma}
	M\og N\, (x-t,x+t)
	=x+\cfrac{\gamma_1t^2}{x-\cfrac{\frac{\gamma_2}{\gamma_1}\,t^2}
	{x-\cfrac{\bigl(\frac{\gamma_3}{\gamma_2}-\frac{\gamma_2}{\gamma_1}\bigr)t^2}
	{x-\cdots}}}\,.
\ee
In the generic case $z(\ba,\bb)=1$ the coefficients $\gamma_1,\gamma_2,\gamma_3$
are given by \eqref{gamma-gauss-first}, which yields
\[
\begin{aligned}
	\gamma_1&=\tfrac12(a_1+b_1),\qquad
	\frac{\gamma_2}{\gamma_1}=\frac14\Bigl((a_1-b_1)^2+\frac{4(a_2+b_2)}{a_1+b_1}\Bigr),\\
	\frac{\gamma_3}{\gamma_2}&=-\frac14\cdot
	\frac{2(a_1^2-b_1^2)(a_1^2-4a_2-b_1^2+4b_2)-16(a_3+b_3)}
	{(a_1+b_1)(a_1-b_1)^2+4(a_2+b_2)} .
\end{aligned}
\]
Substituting these expressions into \eqref{cf-MogNsym-gamma} we obtain the
continued fraction in terms of the coefficients of the means $M$ and $N$:
\bes\displaystyle 
	\begin{aligned}
		M &\og N\, (x-t,x+t) =\\
		&= x+ \cfrac{\tfrac12t^2(a_1+b_1)}
{x-\cfrac{\tfrac14t^2 \left((a_1-b_1)^2+\frac{4(a_2+b_2)}{a_1+b_1}\right)}
{x+\cfrac{\tfrac14 t^2 \left((a_1-b_1)^2+\tfrac{4 (a_2+b_2)}{a_1+b_1}
+\tfrac{2(a_1^2-b_1^2)(a_1^2-4a_2-b_1^2+4b_2)-16(a_3+b_3)}
{(a_1+b_1)(a_1-b_1)^2+4(a_2+b_2)}\right)}{x-\cdots}}}
	\end{aligned}
\ees
Here the third partial numerator, written with the sign $+$, equals
$-\nu_3t^2=(\gamma_2/\gamma_1-\gamma_3/\gamma_2)\,t^2$.

Under the assumptions of Proposition~\ref{prop-first}, \eqref{cf-MogNst-C} begins
as
\bes
	M\og N\, (s,t)
	=A+\cfrac{\gamma_1B^2}{A-\cfrac{\frac{\gamma_2}{\gamma_1}\,B^2}
	{A-\cfrac{\bigl(\frac{\gamma_3}{\gamma_2}-\frac{\gamma_2}{\gamma_1}\bigr)B^2}
	{A-\cdots}}}\,,
\ees
which, if $z(\ba,\bb)=1$, reads
\bes
	\begin{aligned}
	M& \og N \, (s,t) =\\
	&=A+\cfrac{\tfrac{1}{2}B^2(a_1+b_1)}
	{\,A-\cfrac{\tfrac{1}{4} B^2 \bigl((a_1-b_1)^2
	+\tfrac{4(a_2+b_2)}{a_1+b_1}\bigr)}
	{\,A+\cfrac{\tfrac14 B^2\left((a_1-b_1)^2+\tfrac{4(a_2+b_2)}{a_1+b_1}
	+\tfrac{2(a_1^2-b_1^2)(a_1^2-4a_2-b_1^2+4b_2)-16(a_3+b_3)}
	{(a_1+b_1)(a_1-b_1)^2+4(a_2+b_2)}\right)}{\,A-\cdots}}}\,.
\end{aligned}
\ees

\begin{rem}\label{rem-first-pairs}
\begin{enumerate}
\item By the recursion \eqref{alg-T-rec}, in the regular case the coefficients
$\gamma_0,\dots,\gamma_n$ of \eqref{MogNexp} (equivalently, the expansion of
$M\og N\,(x-t,x+t)$ up to order $x^{-2n+1}$) determine exactly the first $n$
numerators $\nu_1,\dots,\nu_n$; conversely, the approximant with $n$ numerators
agrees with $M\og N\,(x-t,x+t)$ up to order $x^{-2n+1}$.
\item Since $\gamma_1=\tfrac12(a_1+b_1)$ by \eqref{gamma-gauss}, the case
$a_1+b_1=0$ gives $\rho_1\ge2$, so the $C$-fraction is not regular. Examples are
collected in subsection~\ref{subsection-nonregular}.
\item Whether the $C$-fraction is regular for all $m$ is decided by the Hankel
determinants
\[
	H_k^{(\ell)}=\det\bigl(\gamma_{\ell+i+j}\bigr)_{i,j=0}^{k-1},\qquad
	k\in\bN,\ \ell=1,2,
\]
of $(\gamma_n)$. By \cite[Theorem~7.2]{JonesThron}, the series $\Phi$ has a
corresponding regular $C$-fraction $1+\K_{n=1}^{\infty}(a_nw/1)$ with all
$a_n\neq0$ if and only if $H_k^{(1)}\neq0$ and $H_k^{(2)}\neq0$ for all
$k\in\bN$. By the uniqueness in Proposition~\ref{prop-LS}, this fraction is the
$C$-fraction \eqref{alg-T} of $\Phi$, with $\rho_m=1$ and $\nu_m=-a_m$ for all
$m$. Verification of the Hankel determinant condition for the compounds of means requires a different set of techniques and is left for future research.
\end{enumerate}
\end{rem}

\section{Examples and applications} \label{sec-exa}

We now apply the $C$-fractions of Section~\ref{sec-cf} to specific compound
means: the classical compounds of the arithmetic, geometric and harmonic means,
Gauss's constant and related constants, the Ramanujan AGM continued fraction,
compounds with nonregular $C$-fractions, and the compounds of power means.

\subsection{Generating functions}\label{subsection-genfun}

Write
\bes
	F(w)={}_2F_1\bigl(\tfrac12,\tfrac12;1;w\bigr)=\sum_{n\ge0}f_nw^n,\qquad
	f_n=\Bigl(\frac{(1/2)_n}{n!}\Bigr)^2=\Bigl(\binom{2n}{n}4^{-n}\Bigr)^2 .
\ees
Here the series is the hypergeometric series \cite[(15.2.1)]{NIST}, and the
second expression for $f_n$ follows from \cite[(5.2.8)]{NIST} with $a=1$; the
same coefficients appear in the series \cite[(19.5.1)]{NIST} for the complete
elliptic integral $K$.

The generating functions \eqref{def-Phi} of the classical compounds are
\be\label{Phi-classical}
	\Phi_{A\og H}(w)=\Phi_G(w)=\sqrt{1-w},\ \ 
	\Phi_{A\og G}(w)=\frac1{F(w)},\ \ 
	\Phi_{G\og H}(w)=(1-w)F(w).
\ee
For the compounds of the arithmetic, geometric and harmonic means the
series \eqref{Phi-series} is convergent and represents the compound: for
$0\le t<x$, \eqref{def-Phi} holds as an equality of functions, with $\Phi$ given
by \eqref{Phi-classical}. 
The first relation of \eqref{Phi-classical}
is trivial, the second one relies on Gauss's formula for
	the arithmetic-geometric mean (see \cite[Theorem~1.1]{BorweinBorwein-1987}
	and \cite[Remark~3.3]{BurMih-Gauss}), and the third one follows from 
	(see relation~(3.6) of \cite{BurMih-Gauss})
\be\label{relation-GH-AG}
	G\og H=\frac{G^2}{A\og G}.
\ee

To these we add the compound $Q\og G$ of the quadratic and geometric means.
Since $Q(s,t)^2=A(s^2,t^2)$
and $G(s,t)^2=G(s^2,t^2)$, the squares of the sequences \eqref{compound} for
$M=Q$, $N=G$ are the corresponding sequences for $M=A$, $N=G$ with the
arguments $s^2,t^2$, so that
\be\label{QG-AG}
	Q\og G\,(s,t)^2=A\og G\,(s^2,t^2).
\ee
Let $0\le t<x$ and put $X=x^2+t^2$, $Y=2xt$. Then $(x\mp t)^2=X\mp Y$,
$0\le Y<X$ and $Y^2/X^2=4w/(1+w)^2$, so by \eqref{QG-AG}, the homogeneity of
$A\og G$ and Gauss's formula,
\[
	Q\og G\,(x-t,x+t)^2=A\og G\,(X-Y,X+Y)
	=\frac{X}{F\bigl(4w/(1+w)^2\bigr)} .
\]
The quadratic transformation \cite[(15.8.21)]{NIST} with $a=b=\tfrac12$ and
$z=w^2$ is the Landen identity \cite[Theorem~1.2(a)]{BorweinBorwein-1987}
\bes
	F\Bigl(\frac{4w}{(1+w)^2}\Bigr)=(1+w)\,F(w^2),\qquad 0\le w<1,
\ees
and since $X=x^2(1+w)$, we obtain
$Q\og G\,(x-t,x+t)=x\,F(w^2)^{-1/2}$. Hence \eqref{def-Phi} holds as an equality
of functions also for $Q\og G$, with the even generating function
\be\label{def-Phi-QG}
	\Phi_{Q\og G}(w)=F(w^2)^{-1/2}.
\ee

\subsection{Arithmetic, geometric and harmonic means}\label{subsection-examples-AGH}

In \cite{ElVu-2014-09} we may find the asymptotic expansions of the arithmetic, geometric and harmonic means.
The recursion \eqref{gamma-gauss} gives the expansions obtained in
\cite{BurEl-2015} and \cite[Theorems~3.2, 3.5 and~3.7]{BurMih-Gauss},
\[
\begin{aligned}
	A\og G\,(x-t,x+t)&=x-\tfrac14t^2x^{-1}-\tfrac5{64}t^4x^{-3}
	-\tfrac{11}{256}t^6x^{-5}-\tfrac{469}{16384}t^8x^{-7}+\O(x^{-9}),\\
	A\og H\,(x-t,x+t)&=x-\tfrac12t^2x^{-1}-\tfrac18t^4x^{-3}
	-\tfrac1{16}t^6x^{-5}-\tfrac5{128}t^8x^{-7}+\O(x^{-9}),\\
	G\og H\,(x-t,x+t)&=x-\tfrac34t^2x^{-1}-\tfrac7{64}t^4x^{-3}
	-\tfrac{11}{256}t^6x^{-5}-\tfrac{375}{16384}t^8x^{-7}+\O(x^{-9}),
\end{aligned}
\]
and the recursion \eqref{alg-T-rec} converts these expansions into the
$C$-fractions with the numerators listed below.

For the compound ${A\og H}=G$ the $C$-fraction is explicit. With
$E(w)=\tfrac12\bigl(1-\sqrt{1-w}\bigr)$ one has $E=\tfrac14w/(1-E)$, so the
fraction with all numerators $\tfrac14$ equals $E$, while
$1-\Phi_G=2E=\tfrac12w/(1-E)$. Hence $\rho_m=1$ for all $m$, $\nu_1=\tfrac12$ and
$\nu_m=\tfrac14$ for $m\ge2$. For $A\og G$ and $G\og H$ the recursion
\eqref{alg-T-rec}, carried out in exact rational arithmetic, gives $\rho_m=1$ at
every computed level, in particular at all levels used below.

As long as $\rho_m=1$, Corollary~\ref{cor-MogN-st} gives for the three compounds
the continued fractions
\be\label{cf-classical}
M\og N \, (x+s,x+t)
=x+A-\cfrac{\nu_1 B^2}{\,x+A-\cfrac{\nu_2 B^2}{\,x+A-\cfrac{\nu_3 B^2}{\,x+A-\cdots}}}\,,
\ee
where for $A\og H=G$ all levels are of this form, and for $A\og G$ and
$G\og H$ all computed levels are; the first numerators are
\begin{align}
A\og G:\quad &(\nu_m)_{m\in\bN}=\Bigl(\tfrac14,\ \tfrac{5}{16},\ \tfrac{19}{80},\
\tfrac{409}{1520},\ \tfrac{30095}{124336},\ \dots\Bigr), \label{coef-nu-AG} \\[2pt]
A\og H=G:\quad &(\nu_m)_{m\in\bN}=\Bigl(\tfrac12,\ \tfrac14,\ \tfrac14,\ \tfrac14,\
\tfrac14,\ \dots\Bigr), \notag \\[2pt]
G\og H:\quad &(\nu_m)_{m\in\bN}=\Bigl(\tfrac34,\ \tfrac{7}{48},\ \tfrac{83}{336},\
\tfrac{2067}{9296},\ \tfrac{17787}{70384},\ \dots\Bigr). \notag
\end{align}

The computed values suggest that in each case $\nu_m\to\tfrac14$ as
$m\to\infty$. Namely, for $m=37,\dots,40$ one finds
\[
\begin{aligned}
A\og G:\quad &\nu_m\approx0.24903,\ 0.25103,\ 0.24909,\ 0.25097,\\
G\og H:\quad &\nu_m\approx0.25088,\ 0.24889,\ 0.25083,\ 0.24896.
\end{aligned}
\]
These numerical checks also suggest that the $C$-fractions of $A\og G$ and $G\og H$
are regular for all $m$, with positive numerators tending to $\tfrac14$, and
that \eqref{cf-classical} converges at $x=0$ to the value of the compound. A
rigorous proof of these properties requires different techniques, such as a
measure-theoretic approach through the Hankel determinants of
Remark~\ref{rem-first-pairs}.

\begin{rem}
Since $A\og G\,(x-t,x+t)=x/{}_2F_1(\tfrac12,\tfrac12;1;t^2/x^2)$, the numerators
$\nu_m$ for $A\og G$ can also be computed as the coefficients of the continued
fraction $1/(1-\nu_1w/(1-\nu_2w/(1-\cdots)))$ of
${}_2F_1(\tfrac12,\tfrac12;1;w)$, e.g.\ by the qd algorithm.
\end{rem}

\subsection{Gauss's constant and related constants}\label{subsection-constants}

Gauss's constant \eqref{def-GaussConst} is connected with three of the
compounds above. By definition \eqref{def-GaussConst}, Gauss's constant is expressed through the arithmetic-geometric mean. 
From \eqref{relation-GH-AG}
 we have 
\bes
	G\og H\,(1,\sqrt2)=\frac{\sqrt2}{A\og G\,(1,\sqrt2)},
\ees
that is,
\bes
	\cG=\frac{1}{\sqrt2}\,G\og H\,(1,\sqrt2).
\ees
Further, by \eqref{QG-AG},
\bes
	\cG=\frac{1}{\bigl(Q\og G\,(1,2^{1/4})\bigr)^2}.
\ees

Each of these relations yields approximations of $\cG$ by the approximants of
\eqref{cf-MogNst-C}. For $A\og G$ and $G\og H$ at $(s,t)=(1,\sqrt2)$ we have
$A=\tfrac{1+\sqrt2}{2}$, $B^2=\tfrac{3-2\sqrt2}{4}$ and $\omega=B^2/A^2\approx0.0294$,
and $\rho_m=1$ for all levels used. For $Q\og G$ at $(s,t)=(1,2^{1/4})$ we have $A=\tfrac{1+2^{1/4}}{2}$,
$B=\tfrac{2^{1/4}-1}{2}$ and $\omega\approx0.00747$, and $\rho_m=2$ for all levels
used, 
so that every level contains
$\omega^2\approx5.6\cdot10^{-5}$. Denote by $C_n^{A\og G}$, $C_n^{G\og H}$ and
$C_n^{Q\og G}$ the approximants of \eqref{cf-MogNst-C} with $n$ numerators, and
by $\cG_n$ the approximants of the regular continued fraction
\eqref{GaussConst-scf} of $\cG$. Finally, denote by $\cG_n^{Coh}$ the approximants of
\eqref{GaussConst-Cohen} with $n$ numerators. 
The errors of the numerical approximations are given in Table~\ref{tab-Gauss}.
\begin{table}[h!]
\small
\[
	\begin{array}{c|l|l|l|l|l}
	n & |\cG-1/C_n^{A\og G}| & |\cG-C_n^{G\og H}/\sqrt2|
	  & |\cG-1/(C_n^{Q\og G})^2| & |\cG-\cG_n^{Coh}| & |\cG-\cG_n| \\\hline
	0 & 6.2\cdot10^{-3}  & 1.9\cdot10^{-2}  & 1.2\cdot10^{-5}  & 7.0\cdot10^{-3}  & 8.3\cdot10^{-1}\\
	1 & 5.8\cdot10^{-5}  & 8.2\cdot10^{-5}  & 2.4\cdot10^{-10} & 5.2\cdot10^{-5}  & 1.7\cdot10^{-1}\\
	2 & 4.1\cdot10^{-7}  & 6.0\cdot10^{-7}  & 2.8\cdot10^{-15} & 4.1\cdot10^{-7}  & 1.3\cdot10^{-3}\\
	3 & 3.3\cdot10^{-9}  & 4.0\cdot10^{-9}  & 4.7\cdot10^{-20} & 3.3\cdot10^{-9}  & 1.9\cdot10^{-5}\\
	4 & 2.4\cdot10^{-11} & 3.0\cdot10^{-11} & 5.8\cdot10^{-25} & 2.6\cdot10^{-11} & 1.5\cdot10^{-6}\\
	5 & 1.9\cdot10^{-13} & 2.1\cdot10^{-13} & 9.0\cdot10^{-30} & 2.1\cdot10^{-13} & 2.4\cdot10^{-8}\\
	6 & 1.4\cdot10^{-15} & 1.6\cdot10^{-15} & 1.2\cdot10^{-34} & 1.7\cdot10^{-15} & 1.0\cdot10^{-9}\\
	7 & 1.0\cdot10^{-17} & 1.2\cdot10^{-17} & 1.7\cdot10^{-39} & 1.4\cdot10^{-17} & 6.0\cdot10^{-10}\\
	8 & 7.7\cdot10^{-20} & 8.7\cdot10^{-20} & 2.3\cdot10^{-44} & 1.1\cdot10^{-19} & 2.0\cdot10^{-10}
	\end{array}
\]
\caption{Errors of the approximations of Gauss's constant $\cG$.}\label{tab-Gauss}
\end{table}

The fractions for $A\og G$ and $G\og H$ gain about two decimal digits per level,
as does the continued fraction \eqref{GaussConst-Cohen}, the nonregular
fraction for $Q\og G$ about five, while the regular continued fraction of $\cG$
gains only about one decimal digit per term. The theta-type
series \eqref{GaussConst-series1}--\eqref{GaussConst-series2} converge much
faster, but they are built from powers of $e^{-\pi}$, the lemniscatic value of
the quantity $e^{-\pi K(1-k^2)/K(k^2)}$, which for a general modulus $k$ itself
requires the complete elliptic integrals, whereas the approximants of
\eqref{cf-MogNst-C} are obtained from $s$ and $t$ by arithmetic operations alone,
for every compound with an asymptotic expansion.

\subsection{Connection with the Ramanujan AGM continued fraction}\label{sec-ramanujan}

We write $\mathcal{R}(v):=\mathcal{R}(v,v)$ for the diagonal values of the
Ramanujan AGM continued fraction $\mathcal{R}=\mathcal{R}_1$ from \eqref{def-Reta}. Let $s>t>0$ and $k=t/s$. By Gauss's formula
\cite[Theorem~1.1]{BorweinBorwein-1987} and the homogeneity of $A\og G$,
\be\label{mu-Kprime}
	A\og G\,(s,t)=\frac{\pi s}{2K(1-k^2)}\,,
\ee
and, if $1/(A\og G\,(s,t))$ is not an odd integer, which is exactly when all
terms below are defined, the transformation formula
\cite[eq.~(6-1)]{BorCraFee-2004}, rewritten by \eqref{mu-Kprime}, reads
\be\label{Ram-transform}
\begin{aligned}
	\mathcal{R}(s,t)={}&\mathcal{R}\bigl(A\og G\,(s,t)\bigr)
	+\frac{\pi}{\cos\bigl(K(1-k^2)/s\bigr)}\cdot\frac{1}{e^{2K(k^2)/s}-1}\\
	&+8\pi sK(1-k^2)\sum_{d=1,3,5,\dots}
	\frac{(-1)^{(d-1)/2}}{4K(1-k^2)^2-\pi^2d^2s^2}
	\cdot\frac{1}{e^{\pi dK(k^2)/K(1-k^2)}-1}\,,
\end{aligned}
\ee
so that its leading term is the diagonal value $\mathcal{R}$ taken at the point
$A\og G\,(s,t)$.

The regime $s\approx t$ is singled out in \cite{BorCraFee-2004} as the
computationally difficult one: there the sech series for $\mathcal{R}(s,t)$
converge slowly \cite[\S3]{BorCraFee-2004}, on the diagonal the fraction itself
converges more slowly than geometrically
\cite[Theorem~7.5, Remark~7.6]{BorCraFee-2004}, and for $t<s$ close to $s$,
\cite[Algorithm~8.1]{BorCraFee-2004} evaluates $\mathcal{R}(s,t)$ by
\eqref{Ram-transform}. The continued fraction   for
$A\og G$ behaves in the opposite way. Since every level contains
$\omega=B^2/A^2$, which is small when $s\approx t$, its approximants appear, as
observed numerically, to be most accurate in this regime. Indeed, the continued
fraction derived in this paper originated from an asymptotic expansion whose
quality of approximation improves as the arguments become relatively closer.
Therefore, in this regime a few levels of \eqref{cf-classical} at $x=0$
approximate the argument $A\og G\,(s,t)$ of the leading term of
\eqref{Ram-transform} and, by \eqref{mu-Kprime}, also $K(1-k^2)$. The other two
ingredients of \eqref{Ram-transform}, $K(k^2)$ and the diagonal value of
$\mathcal{R}$, are computed separately, as shown in the following example.

\begin{exa}\label{exa-ram-points}
Take $(s,t)=(1,\tfrac1{\sqrt2})$, $(s,t)=(2,\tfrac{19}{10})$ and
$(s,t)=(2,\tfrac{199}{100})$, for which $k^2=\tfrac12$, $k=\tfrac{19}{20}$ and
$k=\tfrac{199}{200}$, and $\omega=B^2/A^2=17-12\sqrt2\approx0.0294$,
$\omega=\tfrac1{1521}$ and $\omega=\tfrac1{159201}$, respectively. We evaluate $\mathcal{R}(s,t)$ by
\eqref{Ram-transform}, which requires
\begin{enumerate}
\item[(a)] the argument $A\og G\,(s,t)$ of the leading term;
\item[(b)] $K(1-k^2)=\pi s/\bigl(2\,A\og G\,(s,t)\bigr)$, by \eqref{mu-Kprime};
\item[(c)] $K(k^2)=\pi/\bigl(2\,A\og G\,(1,k')\bigr)$, where $k'=\sqrt{1-k^2}$;
\item[(d)] the diagonal value of $\mathcal{R}$ at the point $A\og G\,(s,t)$.
\end{enumerate}
Items (a) and (b) are both given by the approximants $C_n^{A\og G}$ of
\eqref{cf-classical}  at $x=0$ with coefficients \eqref{coef-nu-AG}. 
We denote by $\mathcal{R}_{C_n}$ the right-hand
side of \eqref{Ram-transform} with $A\og G\,(s,t)$ replaced by $C_n^{A\og G}$
in (a) and (b). Item (c) lies far from the diagonal: for
$(s,t)=(2,\tfrac{19}{10})$ one has $k'=\tfrac{\sqrt{39}}{20}$ and
$\omega=\bigl((1-k')/(1+k')\bigr)^2\approx0.275$, and five levels of
\eqref{cf-classical} give $K(k^2)$ only to within $8.5\cdot10^{-7}$; for
$(s,t)=(2,\tfrac{199}{100})$ one has $\omega\approx0.670$ and the error is
$1.6\cdot10^{-3}$. We therefore compute $K(k^2)$ by the AGM iteration. Item (d)
is computed from the digamma form of $\mathcal{R}(v,v)$ given
in \eqref{R-2F1-Psi}.

At the lemniscatic point $k^2=\tfrac12$, i.e.\ for $(s,t)=(1,\tfrac1{\sqrt2})$,
one has $K(k^2)=K(1-k^2)=K(\tfrac12)$, so that by \eqref{mu-Kprime} and
\eqref{GaussConst-K} the single value
$A\og G\,\bigl(1,\tfrac1{\sqrt2}\bigr)=1/(\sqrt2\,\cG)=0.847213084793\ldots$
determines both elliptic integrals in \eqref{Ram-transform}. This point,
however, does not lie in the regime $s\approx t$.

For pairs $(s,t)$ observed in this example, 
for the purpose of comparison, 
the value of $\mathcal{R}(s,t)$ can be computed to the desired precision
either by \eqref{Ram-transform} or with the direct evaluation of \eqref{def-Reta}.
The beginning of their decimal representations reads as
\[
\begin{aligned}
	\mathcal{R}\bigl(1,\tfrac1{\sqrt2}\bigr)&=0.88549061068846864\ldots,\\
	\mathcal{R}\bigl(2,\tfrac{19}{10}\bigr)&=1.31505339305480538\ldots,\\
	\mathcal{R}\bigl(2,\tfrac{199}{100}\bigr)&=1.08556104781232226\ldots .
\end{aligned}
\]

Table~\ref{tab-Ram} compares these values with the approximants
$\mathcal{R}_n$ of \eqref{def-Reta}, where $\mathcal{R}_n$ is the fraction
truncated after its $n$th partial denominator, and with $\mathcal{R}_{C_n}$.
\begin{table}[ht]
\small
\setlength{\arraycolsep}{3pt}
\[
	\begin{array}{c|l|l|l|l|l|l}
	 & \multicolumn{2}{c|}{(s,t)=(1,\tfrac1{\sqrt2})}
	 & \multicolumn{2}{c|}{(s,t)=(2,\tfrac{19}{10})}
	 & \multicolumn{2}{c}{(s,t)=(2,\tfrac{199}{100})}\\
	n & |\mathcal{R}-\mathcal{R}_n|
	  & |\mathcal{R}-\mathcal{R}_{C_n}|
	  & |\mathcal{R}-\mathcal{R}_n|
	  & |\mathcal{R}-\mathcal{R}_{C_n}|
	  & |\mathcal{R}-\mathcal{R}_n|
	  & |\mathcal{R}-\mathcal{R}_{C_n}|\\\hline
	1 & 1.1\cdot10^{-1} & 8.4\cdot10^{-6} & 6.8\cdot10^{-1} & 6.8\cdot10^{-9}  & 9.1\cdot10^{-1} & 9.6\cdot10^{-13}\\
	2 & 2.2\cdot10^{-1} & 6.0\cdot10^{-8} & 8.8\cdot10^{-1} & 1.1\cdot10^{-12} & 6.8\cdot10^{-1} & 1.4\cdot10^{-18}\\
	3 & 2.4\cdot10^{-2} & 4.8\cdot10^{-10} & 3.3\cdot10^{-1} & 1.9\cdot10^{-16} & 5.4\cdot10^{-1} & 2.4\cdot10^{-24}\\
	4 & 1.1\cdot10^{-1} & 3.5\cdot10^{-12} & 7.3\cdot10^{-1} & 3.0\cdot10^{-20} & 5.5\cdot10^{-1} & 3.7\cdot10^{-30}\\
	5 & 7.3\cdot10^{-3} & 2.7\cdot10^{-14} & 2.1\cdot10^{-1} & 5.1\cdot10^{-24} & 4.0\cdot10^{-1} & 6.0\cdot10^{-36}\\
	6 & 6.4\cdot10^{-2} & 2.0\cdot10^{-16} & 6.5\cdot10^{-1} & 8.2\cdot10^{-28} & 4.8\cdot10^{-1} & 9.2\cdot10^{-42}\\
	7 & 2.6\cdot10^{-3} & 1.5\cdot10^{-18} & 1.5\cdot10^{-1} & 1.4\cdot10^{-31} & 3.2\cdot10^{-1} & 1.5\cdot10^{-47}\\
	\vdots & \multicolumn{1}{c|}{\vdots} & \multicolumn{1}{c|}{\vdots} & \multicolumn{1}{c|}{\vdots} & \multicolumn{1}{c|}{\vdots} & \multicolumn{1}{c|}{\vdots} & \multicolumn{1}{c}{\vdots}\\
	432 & 3.3\cdot10^{-64} & 2.2\cdot10^{-922} & 1.1\cdot10^{-8} & 8.5\cdot10^{-1640} & 7.8\cdot10^{-2} & 3.0\cdot10^{-2514}\\
	433 & 3.5\cdot10^{-69} & 1.6\cdot10^{-924} & 1.3\cdot10^{-12} & 1.4\cdot10^{-1643} & 1.7\cdot10^{-3} & 4.7\cdot10^{-2520}\\
	434 & 1.7\cdot10^{-64} & 1.2\cdot10^{-926} & 9.6\cdot10^{-9} & 2.3\cdot10^{-1647} & 7.8\cdot10^{-2} & 7.4\cdot10^{-2526}\\
	\vdots & \multicolumn{1}{c|}{\vdots} & \multicolumn{1}{c|}{\vdots} & \multicolumn{1}{c|}{\vdots} & \multicolumn{1}{c|}{\vdots} & \multicolumn{1}{c|}{\vdots} & \multicolumn{1}{c}{\vdots}\\
	758 & 5.0\cdot10^{-113} & 1.1\cdot10^{-1615} & 1.0\cdot10^{-15} & 2.1\cdot10^{-2873} & 3.4\cdot10^{-2} & 2.4\cdot10^{-4406}\\
	759 & 1.7\cdot10^{-118} & 8.2\cdot10^{-1618} & 4.3\cdot10^{-20} & 3.5\cdot10^{-2877} & 2.0\cdot10^{-4} & 3.7\cdot10^{-4412}\\
	760 & 2.5\cdot10^{-113} & 6.1\cdot10^{-1620} & 9.4\cdot10^{-16} & 5.8\cdot10^{-2881} & 3.3\cdot10^{-2} & 5.8\cdot10^{-4418}\\
	\vdots & \multicolumn{1}{c|}{\vdots} & \multicolumn{1}{c|}{\vdots} & \multicolumn{1}{c|}{\vdots} & \multicolumn{1}{c|}{\vdots} & \multicolumn{1}{c|}{\vdots} & \multicolumn{1}{c}{\vdots}\\
	1444 & 5.3\cdot10^{-216} & 1.3\cdot10^{-3074} & 1.0\cdot10^{-30} & 3.0\cdot10^{-5469} & 2.8\cdot10^{-3} & 6.7\cdot10^{-8388}\\
	1445 & 5.1\cdot10^{-222} & 9.9\cdot10^{-3077} & 1.2\cdot10^{-35} & 4.9\cdot10^{-5473} & 3.7\cdot10^{-6} & 1.1\cdot10^{-8393}\\
	1446 & 2.7\cdot10^{-216} & 7.4\cdot10^{-3079} & 9.4\cdot10^{-31} & 8.1\cdot10^{-5477} & 2.8\cdot10^{-3} & 1.7\cdot10^{-8399}
	\end{array}
\]
\caption{Errors of the approximants $\mathcal{R}_n$ of \eqref{def-Reta} and
of $\mathcal{R}_{C_n}$ for $(s,t)=(1,\tfrac1{\sqrt2})$, $(s,t)=(2,\tfrac{19}{10})$ and
$(s,t)=(2,\tfrac{199}{100})$; here $\mathcal{R}$ stands for
$\mathcal{R}(s,t)$.}\label{tab-Ram}
\end{table}

The errors of $\mathcal{R}_n$ oscillate, the approximants with odd $n$ being
considerably more accurate than those with even $n$. Furthermore,
the table agrees with the reasoning that the closer $t$ is to $s$, the
slower $\mathcal{R}_n$ converges and the faster $\mathcal{R}_{C_n}$ does.

\end{exa}

The formula \eqref{Ram-transform} holds for $s>t$. If $s<t$, then, as in
\cite[Algorithm~8.1]{BorCraFee-2004}, one uses \eqref{Ram-AGM} in the form
$\mathcal{R}(s,t)=2\mathcal{R}\bigl(\tfrac{s+t}{2},\sqrt{st}\bigr)-\mathcal{R}(t,s)$
and evaluates both terms on the right-hand side by \eqref{Ram-transform}, since
in each of them the first argument is the larger one. Both terms have the same
leading-term argument $A\og G\,(t,s)=A\og G\,\bigl(\tfrac{s+t}{2},\sqrt{st}\bigr)=A\og G\,(s,t)$,
so the same approximants $C_n^{A\og G}$ serve for items (a) and (b) of both,
while $K(k^2)$ in item (c) has to be computed for $k=s/t$ and for
$k=2\sqrt{st}/(s+t)$. For $s<t$, e.g.\ $(s,t)=(\tfrac{19}{10},2)$ and $(s,t)=(\tfrac{199}{100},2)$, the
errors of $\mathcal{R}_{C_n}$ exceed those in Table~\ref{tab-Ram} for $(2,\tfrac{19}{10})$
and $(2,\tfrac{199}{100})$ only by a factor of about $2$ and decrease at the same rate, while
among the $\mathcal{R}_n$ the approximants with even $n$ are the more accurate
ones.

All computations in this paper were carried out in Python, the coefficients
$\gamma_n$ and $\nu_m$ in exact rational arithmetic and the numerical values in
Tables~\ref{tab-Gauss} and~\ref{tab-Ram} in arbitrary-precision arithmetic.

\subsection{Nonregular $C$-fractions}\label{subsection-nonregular}

In this subsection we study some examples of the compounds with nonregular $C$-fractions
which, according to Remark~\ref{rem-first-pairs}, we may find when
$a_1+b_1=0$. We recall the means used below: the logarithmic mean
$L(s,t)=\frac{t-s}{\log t-\log s}$, the identric mean
$I(s,t)=e^{-1}\bigl(t^t/s^s\bigr)^{1/(t-s)}$, the Heronian mean
$H\!e(s,t)=\frac{s+\sqrt{st}+t}{3}$, the centroidal mean
$Ce(s,t)=\frac{2(s^2+st+t^2)}{3(s+t)}$, the Seiffert means and the
Neuman--S\'andor mean
\[
	P(s,t)=\frac{t-s}{2\arcsin\frac{t-s}{t+s}},\qquad
	T(s,t)=\frac{t-s}{2\arctan\frac{t-s}{t+s}},\qquad
	\NS(s,t)=\frac{t-s}{2\arcsinh\frac{t-s}{t+s}},
\]
and the Lehmer means $\mathcal{L}_p(s,t)=\frac{s^p+t^p}{s^{p-1}+t^{p-1}}$. Their
asymptotic expansions were obtained in \cite{ElVu-2014-09} for the classical
means,
in \cite{ElVu-2014-04}
for the power means and the Lehmer means, 
in \cite{Vu} 
for the Seiffert means and in
\cite{ElVu-NS} 
for the Neuman--S\'andor mean. In each example below we take the
coefficients $a_k$, $b_k$ of \eqref{Mexp} and \eqref{Nexp} from these
expansions with $s=-t$, compute the coefficients $\gamma_n$ of the compound by
the recursion \eqref{gamma-gauss}, and convert the expansion \eqref{MogNexp}
into the $C$-fraction by Algorithm~\ref{alg-EV}. The examples fall into
three classes.

\subsubsection{Mirror pairs}
Call $(M,N)$ a mirror pair if
$b_k=(-1)^ka_k$ for all $k$, that is, if $N(x-t,x+t)$ is obtained from
$M(x-t,x+t)$ by the formal substitution $t\mapsto it$. Then $a_1+b_1=0$.

\begin{prop}\label{prop-mirror}
Let $(M,N)$ be a mirror pair of symmetric homogeneous means whose Gaussian
compound exists. Then $\gamma_{2n+1}=0$ for all $n$, that is, $\Phi_{M\og N}$ is even.
If, moreover, $\Phi_{M\og N} \neq1$, the $C$-fraction of $\Phi_{M\og N}$ is obtained from the
$C$-fraction of the series $\sum_{m=0}^\infty \gamma_{2m}v^m$ by substituting $v=w^2$;
in particular, all exponents $\rho_m$ of the $C$-fraction of $\Phi_{M\og N}$ are even.
\end{prop}

\begin{proof}
Write $M(x-t,x+t)=x\,\Phi_M(w)$, so that $N(x-t,x+t)=x\,\Phi_M(-w)$. With $A$
and $B$ from \eqref{def-AB}, and $M$, $N$ evaluated at $(x-t,x+t)$,
\[
	A(M,N)= \frac{x}2\bigl(\Phi_M(w)+\Phi_M(-w)\bigr),\qquad
	B(M,N)= \frac{x}2\bigl(\Phi_M(-w)-\Phi_M(w)\bigr),
\]
so $A(M,N)/x$ and $\bigl(B(M,N)/x\bigr)^2$ are power series in $w^2$. By the
invariance of the compound and its symmetry,
\[
	M\og N\,(x-t,x+t)=M\og N\,\bigl(A(M,N)-B(M,N),\,A(M,N)+B(M,N)\bigr),
\]
and by \eqref{def-Phi}
\[
	x\,\Phi_{M\og N}(w)=A(M,N)\,\Phi_{M\og N}\Bigl(\frac{B(M,N)^2}{A(M,N)^2}\Bigr),
\]
whose right-hand side is a power series in $w^2$. Hence $\Phi_{M\og N}$ is even.
Substituting $v=w^2$ in the $C$-fraction of $\sum_{m=0}^\infty \gamma_{2m}v^m$ gives a
representation \eqref{alg-T} of $\Phi_{M\og N}$ with doubled exponents, which is the
$C$-fraction of $\Phi_{M\og N}$ by the uniqueness in Proposition~\ref{prop-LS}.
\end{proof}

As long as $\rho_m=2$, from Theorem~\ref{thm-MogNC} multiplying every
other denominator by $x^2$ we obtain
\be\label{cf-QG-S}
	M\og N\,(x-t,x+t)=x-\cfrac{\nu_1t^4}{x^3-\cfrac{\nu_2t^4}{x-\cfrac{\nu_3t^4}
	{x^3-\cfrac{\nu_4t^4}{x-\cdots}}}}\,,
\ee
whose approximant with $n$ numerators differs from the expansion by
$\O(x^{-4n-3})$.

\begin{exa}[$Q\og G$]\label{exa-QG}
Since $Q(x-t,x+t)=\sqrt{x^2+t^2}$ and $G(x-t,x+t)=\sqrt{x^2-t^2}$, we have, see
\cite[Theorems~3.1 and~3.3]{ElVu-2014-09},
\[
\begin{aligned}
	Q(x-t,x+t)&=x+\tfrac12t^2x^{-1}-\tfrac18t^4x^{-3}+\tfrac1{16}t^6x^{-5}
	-\tfrac5{128}t^8x^{-7}+\O(x^{-9}),\\
	G(x-t,x+t)&=x-\tfrac12t^2x^{-1}-\tfrac18t^4x^{-3}-\tfrac1{16}t^6x^{-5}
	-\tfrac5{128}t^8x^{-7}+\O(x^{-9}),
\end{aligned}
\]
that is, $a_k=\binom{1/2}{k}$ and $b_k=(-1)^k\binom{1/2}{k}$. The recursion
\eqref{gamma-gauss} gives
\[
	Q\og G\,(x-t,x+t)=x-\tfrac18t^4x^{-3}-\tfrac3{64}t^8x^{-7}
	-\tfrac7{256}t^{12}x^{-11}-\tfrac{617}{32768}t^{16}x^{-15}+\O(x^{-19}),
\]
in agreement with the generating function \eqref{def-Phi-QG}.
The exponents computed by Algorithm~\ref{alg-EV} all equal $2$, and the corresponding numerators begin with
$(\nu_m)_{m\in\bN}=\bigl(\tfrac18,\ \tfrac38,\ \tfrac5{24},\ \tfrac{283}{960},\
\tfrac{20277}{90560},\ \dots\bigr)$, so that
\[
	Q\og G\,(x-t,x+t)=x-\cfrac{\frac18t^4}{x^3-\cfrac{\frac38t^4}
	{x-\cfrac{\frac5{24}t^4}{x^3-\cdots}}}\,.
\]
\end{exa}

\begin{exa}[$T\og L$ and $\NS\og P$]\label{exa-mirror}
The pairs $(T,L)$ and $(\NS,P)$ are mirror pairs, since
$\arctan(iu)=i\operatorname{artanh}u$ and $\arcsinh(iu)=i\arcsin u$. The
recursion \eqref{gamma-gauss} gives
\[
\begin{aligned}
	T\og L\,(x-t,x+t)&=x-\tfrac4{45}t^4x^{-3}-\tfrac{3992}{127575}t^8x^{-7}
	-\tfrac{101676812}{5746615875}t^{12}x^{-11}+\O(x^{-15}),\\
	\NS\og P\,(x-t,x+t)&=x-\tfrac{17}{360}t^4x^{-3}
	-\tfrac{125663}{8164800}t^8x^{-7}
	-\tfrac{1503702049}{183891708000}t^{12}x^{-11}+\O(x^{-15}).
\end{aligned}
\]
In both cases, as far as we computed, all exponents given by
\eqref{alg-T-rec} equal $2$, and the numerators in \eqref{cf-QG-S} begin with
\[
\begin{aligned}
T\og L:\quad &(\nu_m)_{m\in\bN}=\Bigl(\tfrac4{45},\ \tfrac{998}{2835},\
\tfrac{17268851}{80918838},\ \dots\Bigr),\\[2pt]
\NS\og P:\quad &(\nu_m)_{m\in\bN}=\Bigl(\tfrac{17}{360},\ \tfrac{125663}{385560},\
\tfrac{284584501517}{1385687911608},\ \dots\Bigr).
\end{aligned}
\]
\end{exa}

\subsubsection{Pairs with $a_1+b_1=0$ that are not mirror pairs}
For such pairs the odd
coefficients $\gamma_{2n+1}$ need not vanish. In all examples below the
exponents computed by the recursion \eqref{alg-T-rec} are $\rho_1=2$ and
$\rho_m=1$ for the remaining computed levels, and for these levels
Theorem~\ref{thm-MogNC} gives
\be\label{cf-q211}
	M\og N\,(x-t,x+t)=x-\cfrac{\nu_1t^4}{x^2\Bigl(x-\cfrac{\nu_2t^2}
	{x-\cfrac{\nu_3t^2}{x-\cdots}}\Bigr)}\,.
\ee

\begin{exa}[$\NS\og H\!e$, $\NS\og I$, $Ce\og L$ and $M_3\og H$]\label{exa-q211}
For these pairs $a_1+b_1=0$: the coefficients $a_1$ of $\NS$, $H\!e$, $I$,
$Ce$ and $L$ are $\tfrac16$, $-\tfrac16$, $-\tfrac16$, $\tfrac13$ and
$-\tfrac13$, and for the power means $a_1+b_1=\tfrac12(p+r-2)$, which vanishes, for example,
for $(p,r)=(3,-1)$, where $M_3$ denotes the power mean of order $3$, whose
definition is written in \eqref{def-powermean}. The recursion \eqref{gamma-gauss} gives
\[
\begin{aligned}
	\NS\og H\!e\,(x-t,x+t)&=x-\tfrac2{45}t^4x^{-3}+\tfrac{13}{7560}t^6x^{-5}\\
	&\qquad-\tfrac{116119}{8164800}t^8x^{-7}+\tfrac{46097}{53887680}t^{10}x^{-9}
	+\O(x^{-11}),\\
	\NS\og I\,(x-t,x+t)&=x-\tfrac1{24}t^4x^{-3}+\tfrac{13}{3240}t^6x^{-5}\\
	&\qquad-\tfrac{16841}{1360800}t^8x^{-7}+\tfrac{121}{51030}t^{10}x^{-9}+\O(x^{-11}),\\
	Ce\og L\,(x-t,x+t)&=x-\tfrac2{45}t^4x^{-3}-\tfrac{22}{945}t^6x^{-5}\\
	&\qquad-\tfrac{1996}{127575}t^8x^{-7}-\tfrac{47114}{4209975}t^{10}x^{-9}
	+\O(x^{-11}),\\
	M_3\og H\,(x-t,x+t)&=x-\tfrac12t^4x^{-3}+\tfrac56t^6x^{-5}\\
	&\qquad-\tfrac{13}6t^8x^{-7}+\tfrac{14}3t^{10}x^{-9}+\O(x^{-11}).
\end{aligned}
\]
As far as we computed, the exponents given by Algorithm~\ref{alg-EV} are $\rho_1=2$
and $\rho_m=1$ for $m\ge2$ for all four compounds, and the same exponents are obtained for
$(p,r)=(\tfrac32,\tfrac12)$, $(\tfrac52,-\tfrac12)$ and $(4,-2)$.
 The numerators in \eqref{cf-q211} begin with
\[
\begin{aligned}
\NS\og H\!e:\quad &(\nu_m)_{m\in\bN}=\Bigl(\tfrac2{45},\ -\tfrac{13}{336},\
-\tfrac{1618061}{196560},\ \dots\Bigr),\\[2pt]
\NS\og I:\quad &(\nu_m)_{m\in\bN}=\Bigl(\tfrac1{24},\ -\tfrac{13}{135},\
-\tfrac{146837}{49140},\ \dots\Bigr),\\[2pt]
Ce\og L:\quad &(\nu_m)_{m\in\bN}=\Bigl(\tfrac2{45},\ \tfrac{11}{21},\ \tfrac{1541}{10395},\
\tfrac{448427}{2288385},\ \dots\Bigr),\\[2pt]
M_3\og H:\quad &(\nu_m)_{m\in\bN}=\Bigl(\tfrac12,\ -\tfrac53,\ -\tfrac{14}{15},\
\tfrac{87}{70},\ \dots\Bigr).
\end{aligned}
\]
\end{exa}

\subsubsection{Trivial compounds}

\begin{exa}[$\mathcal{L}_p\og\mathcal{L}_{2-p}$]\label{exa-Lehmer}
By \cite[Corollary~5.2]{ElVu-2014-04},
\[
\begin{aligned}
	\mathcal{L}_p(x-t,x+t)&=x+(p-1)t^2x^{-1}-\tfrac13p(p-1)(p-2)t^4x^{-3}\\
	&\qquad+\tfrac1{15}p(p-1)(p-2)(2p^2-4p-1)t^6x^{-5}+\O(x^{-7}),
\end{aligned}
\]
and these coefficients change sign under $p\mapsto2-p$, so that $b_k=-a_k$ for
$k\ge1$ and $a_1+b_1=0$. Indeed,
\[
	\mathcal{L}_{2-p}(s,t)=\frac{st^{p-1}+s^{p-1}t}{s^{p-1}+t^{p-1}},\qquad
	\mathcal{L}_p(s,t)+\mathcal{L}_{2-p}(s,t)=\frac{(s+t)(s^{p-1}+t^{p-1})}{s^{p-1}+t^{p-1}}=s+t,
\]
so the arithmetic mean is $(\mathcal{L}_p,\mathcal{L}_{2-p})$-invariant, that is,
$\mathcal{L}_{2-p}=2A-\mathcal{L}_p$ is the functional symmetric mean of
$\mathcal{L}_p$ with respect to $A$ (for the concept of functional symmetric mean see \cite[Section~2.2.1]{ToaderCostin}, where it is called the complementary mean with respect to a given mean, and \cite{Mih-2023-coinciding}). Hence
$\mathcal{L}_p\og\mathcal{L}_{2-p}=A$, all
$\gamma_n$ with $n\ge1$ vanish and $\Phi=1$. This includes the contraharmonic
and the harmonic mean, $\mathcal{L}_2\og H=A$, which form a mirror pair, and
$\mathcal{L}_{3/2}\og G=A$.
\end{exa}

 \subsection{Compounds of the power means}
The $C$-fractions also apply to the compound of two arbitrary power means
(for compounds of power and Lehmer means see \cite{Lehmer-1971}). The power mean of order $p\in\bR$ is defined by
\be\label{def-powermean}
	M_p(s,t)=\Bigl(\frac{s^p+t^p}{2}\Bigr)^{1/p},\qquad p\neq0,
\ee
and for $p=0$ it is the geometric mean $G$.
Using
the coefficients of $M_p\og M_r$ obtained in \cite{Bur-2016} (which may also be calculated by applying corresponding results from \cite{BurMih-Gauss} on coefficients from \cite{ElVu-2016-01}), Proposition~\ref{prop-first} gives
\bes
	\nu_1=\frac{2-\sigma}{4},\qquad
	\nu_2=-\frac{3\delta^2\sigma+2(\sigma-3)(\sigma-2)(\sigma+2)}
	{48\,(\sigma-2)},
\ees
where $\sigma=p+r$ and $\delta=p-r$, provided $\sigma\neq2$ and $\nu_2\neq0$, so
that, by Corollary~\ref{cor-MogN-st},
\[
	M_p\og M_r\,(x+s,x+t)
	=x+A-\cfrac{\nu_1B^2}{\,x+A-\cfrac{\nu_2B^2}{\,x+A-\cdots}}\,.
\]
For $p=1$, $r=0$ this reduces to the fraction of $A\og G$. Moreover,
$M_p\og M_{-p}=G$ for every $p$. Indeed $G(M_p,M_{-p})=G$, so the geometric mean
is $(M_p,M_{-p})$-invariant, that is, $M_{-p}=G^2/M_p$ is the functional
symmetric mean of $M_p$ with respect to $G$,
so for all pairs with $p+r=0$ the $C$-fraction is
that of $A\og H=G$. For $p+r=2$ we have $\gamma_1=0$ and the $C$-fraction is not
regular; examples of such compounds were treated in subsection~\ref{subsection-nonregular}.
Since the power means belong to the class of quasi-arithmetic means, further generalizations may go in that direction. The convergence of their
Gaussian iteration, which is quadratic, was studied by Pasteczka
\cite{Pasteczka-2016,Pasteczka-2018}.

\section*{\normalsize Acknowledgements.}
This work was supported by the Croatian Science Foundation
(HRZZ) under the project UIP-2025-02-8956.


\begin{thebibliography}{10}

\bibitem{BorweinBorwein-1987}
	{\sc J. M. Borwein and P. B. Borwein},
	{\it Pi and the AGM: A Study in Analytic Number Theory and Computational
	Complexity}, Canadian Mathematical Society Series of Monographs and
	Advanced Texts, John Wiley \& Sons, New York, 1987.

\bibitem{BorCra-2004}
	{\sc J. Borwein and R. Crandall},
	{\it On the Ramanujan AGM fraction, II: the complex-parameter case},
	Exp. Math., {\bf 13} (3) (2004), 287--295.

\bibitem{BorCraFee-2004}
	{\sc J. Borwein, R. Crandall and G. Fee},
	{\it On the Ramanujan AGM fraction, I: the real-parameter case},
	Exp. Math., {\bf 13} (3) (2004), 275--285.

\bibitem{Bull-2003}
	{\sc P. S. Bullen}, {\it Handbook of Means and Their Inequalities}, Kluwer Academic Publishers, Dordrecht/Boston/London, 2003.

\bibitem{Bur-2016}
	{\sc T. Buri\'c},
	{\it Asymptotic analysis of the iterative power means}, J. Math. Anal. Appl., {\bf 433} (1) (2016), 701--705.

\bibitem{BurEl-2015}
	{\sc T. Buri\'c and N. Elezovi\'c},
	{\it Asymptotic expansion of the arithmetic-geometric mean and related inequalities}, J. Math. Inequal., {\bf 9} (4) (2015), 1181--1190.

\bibitem{BurEl-2017}
	{\sc T. Buri\'c and N. Elezovi\'c},
	{\it Computation and analysis of the asymptotic expansions of the compound means}, Appl. Math. Comput., {\bf 303} (2017), 48--54.

\bibitem{BurElMih-2024} {\sc T. Buri\'c, N. Elezovi\'c and L. Mihokovi\'c}, {\it Asymptotic expansions of the Archimedean compounds}, Aequationes Math., {\bf 98} (4) (2024), 979--999.

\bibitem{BurMih-Gauss} {\sc T. Buri\'c and L. Mihokovi\'c}, {\it Complete asymptotic expansion of the compound means with applications}, J. Class. Anal., {\bf 22} (1) (2023), 67--79.

\bibitem{BurMihMil-2026}
	{\sc T. Buri\'c, L. Mihokovi\'c and T. Milas},
	{\it Asymptotic analysis of nonsymmetric Gaussian and Archimedean compound means},
	submitted.

\bibitem{ChenElVu-2013}
       {\sc C.-P. Chen, N. Elezovi\'c and L. Vuk\v{s}i\'c},
        {\it Asymptotic formulae associated with the Wallis power function and digamma function}, J. Class. Anal., {\bf 2} (2) (2013), 151--166.

\bibitem{Cohen-2026}
	{\sc H. Cohen},
	{\it Continued fractions of polynomial type: theory and encyclopedic
	dictionary}, arXiv:2607.06581 (2026).

\bibitem{El-2015-classical}
   {\sc N. Elezovi\'c},
{\it Asymptotic inequalities and comparison of classical means},
J. Math. Inequal., {\bf 9} (1) (2015), 177--196.

\bibitem{ElVu-2016-01} {\sc N. Elezovi\'c and L. Mihokovi\'c}, {\it Asymptotic behavior of power means}, Math. Inequal. Appl., {\bf 19} (4) (2016), 1399--1412.

\bibitem{ElVu-2014-10}
    {\sc N. Elezovi\'c and L. Vuk\v si\'c},
{\it Asymptotic expansions of integral means and applications to the ratio of gamma functions},
Appl. Math. Comput., {\bf 235} (2014), 187--200.

\bibitem{ElVu-2014-09}
   {\sc N. Elezovi\'c and L. Vuk\v si\'c},
{\it Asymptotic expansions of bivariate classical means and related inequalities},
J. Math. Inequal., {\bf 8} (4) (2014), 707--724.

\bibitem{ElVu-2014-04}
    {\sc N. Elezovi\'c and L. Vuk\v si\'c},
{\it Asymptotic expansions and comparison of bivariate parameter means},
Math. Inequal. Appl., {\bf 17} (4) (2014), 1225--1244.

\bibitem{ElVu-NS}
	{\sc N. Elezovi\'c and L. Vuk\v si\'c},
	{\it Neuman--S\'andor mean, asymptotic expansions and related inequalities},
	J. Math. Inequal., {\bf 9} (4) (2015), 1337--1348.

\bibitem{Erd} {\sc A. Erd\'elyi}, {\it Asymptotic Expansions}, Dover Publications, New York (1956).

\bibitem{Finch-2003} {\sc S. R. Finch}, {\it Mathematical Constants},
Encyclopedia of Mathematics and its Applications {\bf 94},
Cambridge University Press, Cambridge (2003).

\bibitem{JonesThron} {\sc W. B. Jones and W. J. Thron}, {\it Continued
Fractions: Analytic Theory and Applications}, Encyclopedia of Mathematics and
its Applications {\bf 11}, Addison-Wesley, Reading, MA (1980).

\bibitem{Lehmer-1971}
	{\sc D. H. Lehmer},
	{\it On the compounding of certain means},
	J. Math. Anal. Appl., {\bf 36} (1) (1971), 183--200.

\bibitem{LeightonScott-1939}
	{\sc W. Leighton and W. T. Scott},
	{\it A general continued fraction expansion},
	Bull. Amer. Math. Soc., {\bf 45} (1939), 596--605.

\bibitem{Mih-2023-coinciding} {\sc L. Mihokovi\'c}, {\it Coinciding mean of the two symmetries on the set of mean functions}, Axioms, {\bf 12} (3) (2023), Article ID 238.

\bibitem{OEIS-A053002}
{\sc OEIS Foundation Inc.},
{\it The On-Line Encyclopedia of Integer Sequences}, Sequence A053002
(continued fraction for Gauss's constant),
\url{https://oeis.org/A053002}.

\bibitem{NIST} {\sc F. W. J. Olver, D. W. Lozier, R. F. Boisvert and
C. W. Clark (eds.)}, {\it NIST Handbook of Mathematical Functions}, Cambridge
University Press, Cambridge (2010).

\bibitem{Pasteczka-2016}
	{\sc P. Pasteczka},
	{\it Iterated quasi-arithmetic mean-type mappings},
	Colloq. Math., {\bf 144} (2) (2016), 215--228.

\bibitem{Pasteczka-2018}
	{\sc P. Pasteczka},
	{\it On the quasi-arithmetic Gauss-type iteration},
	Aequationes Math., {\bf 92} (6) (2018), 1119--1128.

\bibitem{Sokal-2023}
	{\sc A. D. Sokal},
	{\it A simple algorithm for expanding a power series as a continued fraction},
	Expo. Math., {\bf 41} (2023), 245--287.

\bibitem{ToaderCostin} {\sc G. Toader and I. Costin}, {\it Means in Mathematical Analysis: Bivariate Means}, Mathematical Analysis and its Applications Series, Academic Press, Elsevier (2018).

\bibitem{VigrenDieckmann-2020}
	{\sc E. Vigren and A. Dieckmann},
	{\it Simple solutions of lattice sums for electric fields due to infinitely
	many parallel line charges}, Symmetry, {\bf 12} (6) (2020), Article ID 1040.

\bibitem{Vu}
	{\sc L. Vuk\v si\'c},
	{\it Seiffert means, asymptotic expansions and inequalities},
	Rad Hrvat. Akad. Znan. Umjet. Mat. Znan., {\bf 19} (2015), 129--142.


\end{thebibliography}
\end{document}